\documentclass[11pt]{amsart}
\usepackage[margin=1.1in]{geometry}
\usepackage{amsmath,amssymb,amsthm,enumitem}
\usepackage[colorlinks=true,linkcolor=blue,citecolor=blue]{hyperref}

\newtheorem{theorem}{Theorem}[section]
\newtheorem{lemma}[theorem]{Lemma}
\newtheorem{proposition}[theorem]{Proposition}
\newtheorem{corollary}[theorem]{Corollary}
\theoremstyle{definition}
\newtheorem{definition}[theorem]{Definition}
\newtheorem{example}[theorem]{Example}
\theoremstyle{remark}
\newtheorem{remark}[theorem]{Remark}

\newcommand{\Z}{\mathbb{Z}}

\title{Reversibility of column extensions for $Y$-frieze patterns}
\author{Taiki Resnick}
\address{Department of Mathematics\\
Faculty of Science and Engineering\\
Waseda University\\
3-4-1 Okubo, Shinjuku-ku, Tokyo, 169-8555, Japan}
\email{resnick.taiki@akane.waseda.jp}

\subjclass[2020]{05B45, 13F60}

\keywords{$Y$-frieze patterns, Coxeter frieze patterns, frieze patterns, quiddity sequences}

\begin{document}

\begin{abstract}
We continue our study of $Y$-frieze patterns of type $A_r$ by means of identities between
their columns. We show that every arithmetic $Y$-frieze pattern of type $A_{r+1}$ is, up to
translation, a column extension of an arithmetic $Y$-frieze pattern of type $A_r$. This
reduction is carried out solely in terms of the entries of the $Y$-frieze pattern, without
assuming that it lifts to a Coxeter frieze pattern. We also describe exactly how a lift of
the smaller pattern extends to the larger one. As a consequence, we obtain a proof by
induction on $r$ of the conjecture of de Saint Germain that every arithmetic $Y$-frieze
pattern of type $A_r$ arises from a Coxeter frieze pattern. This proof is independent of
those given by Short and Zabolotskii and by Tsang and Wilson. We further obtain a bijection
between Coxeter frieze patterns of width $r$ and arithmetic $Y$-frieze columns of width
$r+1$ whose truncation is an arithmetic column of width $r$. In particular, the number of
such columns is the Catalan number $C_{r+1}$.
\end{abstract}

\maketitle

\section{Introduction}\label{sec:intro}

Frieze patterns were introduced by Coxeter \cite{Cox}. They are arrays of positive integers,
bounded by rows of $1$'s, in which every four adjacent entries forming a diamond satisfy a
unimodular rule. Conway and Coxeter \cite{CC} showed that these patterns correspond to
triangulations of polygons. Through this correspondence, frieze patterns became closely
connected with the cluster algebras of Fomin and Zelevinsky \cite{FZ1}, in which the
unimodular rule appears as an exchange relation; see \cite{ARS} and the survey \cite{MG}. The
theory of cluster algebras has a second family of variables, whose evolution is governed by
$Y$-systems. For finite type, Fomin and Zelevinsky \cite{FZ2} proved that $Y$-systems are
periodic.

De Saint Germain \cite{dSG,dSG2} introduced $Y$-frieze patterns, in which the unimodular rule
is replaced by the relation of a $Y$-system. In type $A_r$, every Coxeter frieze pattern
of width $r$ gives rise to an arithmetic $Y$-frieze pattern, that is, one with positive integer
entries. He conjectured that, conversely, every arithmetic $Y$-frieze pattern of type $A_r$
arises in this way.

In \cite{R} we studied this problem by working directly with the entries of a $Y$-frieze
pattern. We established identities between adjacent columns and derived from them explicit
bounds for the entries. This gave a classification of the arithmetic patterns for $r\le5$,
which confirmed the conjecture in these cases. We also considered the extension of a pattern of
width $r$ to one of width $r+1$ by adding one entry to a column. The conjecture has since been proved for all $r$ by Short and Zabolotskii \cite{SZ} and by Tsang and Wilson \cite{TW}, independently of each other and by different methods.

The present paper is a continuation of \cite{R}, and we keep the notation used there. We prove
the reversibility of column extensions for all $r$ (Theorem~\ref{thm:rev}): every arithmetic
$Y$-frieze pattern of width $r+1$ has a column from which the last entry can be removed so that
the remaining entries generate an arithmetic $Y$-frieze pattern of width $r$. The proof
combines the column identities of \cite{R} with a $p$-adic argument. As a consequence, we
obtain a proof of the conjecture by induction on $r$ (Theorem~\ref{thm:surj}), which does not
use the results of \cite{SZ} or \cite{TW}. Thus there are now three independent proofs. The one
in \cite{SZ} constructs a rational lift of the given pattern and rescales it, the one in
\cite{TW} is based on the combinatorics of triangulated polygons, and the one given here is
based on the reversibility of column extensions. Finally, we show that a Coxeter frieze pattern
of width $r$ is determined by a column of width $r+1$ of this kind, and that this gives a
bijection (Theorem~\ref{thm:main}).

\subsection{Definitions and main results}\label{sec:results}
Fix $r\ge1$. A \emph{Coxeter frieze pattern} of
width $r$ is an array of positive integers $F(i,m)$, $1\le i\le r$, $m\in\Z$, which
together with
\[
  F(0,m)=F(r+1,m)=1,\qquad F(-1,m)=F(r+2,m)=0
\]
satisfies
\begin{equation}\label{eq:Cdiamond}
  F(i,m)F(i,m+1)=1+F(i+1,m)F(i-1,m+1)\qquad(0\le i\le r+1).
\end{equation}
Its quiddity sequence $(a_j)$ is given by $a_m=F(1,m)$ and has period $r+3$. A
\emph{$Y$-frieze pattern} of width $r$ is an array of positive real numbers $b_{i,j}$,
$1\le i\le r$, $j\in\Z$, which together with $b_{0,j}=b_{r+1,j}=0$ satisfies
\begin{equation}\label{eq:Ydiamond}
  b_{i,j}b_{i,j+1}=(1+b_{i+1,j})(1+b_{i-1,j+1}).
\end{equation}
It is \emph{arithmetic} if all $b_{i,j}$ are integers. By \cite{dSG}, and directly from
\eqref{eq:Cdiamond}, the rule
\begin{equation}\label{eq:p}
  b_{i,m}=F(i+1,m)F(i-1,m+1),\qquad 1+b_{i,m}=F(i,m)F(i,m+1)
\end{equation}
defines a map $p_r$ from Coxeter frieze patterns to arithmetic $Y$-frieze patterns of
width $r$. In particular
\begin{equation}\label{eq:quid}
  a_ma_{m+1}=1+b_{1,m}.
\end{equation}

\begin{theorem}\label{thm:surj}
For every $r\ge1$ the map $p_r$ is surjective.
\end{theorem}

This was conjectured by de Saint Germain \cite{dSG,dSG2}. Proofs were given in \cite{SZ} and in
\cite{TW}. Independently of these, we give a further proof, which continues the approach of
\cite{R}; it is completed in Section~\ref{sec:lift}. The three proofs are compared in
Remark~\ref{rem:compare}.

The \emph{column} $j$ of a pattern is $(b_{1,j},\dots,b_{r,j})$. Any tuple of positive
real numbers is a column of a unique $Y$-frieze pattern (Lemma~\ref{lem:next}), which we
say is \emph{generated} by it. An \emph{arithmetic column} is a column of an arithmetic
$Y$-frieze pattern. The \emph{truncation} of $(\gamma_1,\dots,\gamma_r,x)$ is
$(\gamma_1,\dots,\gamma_r)$.

\begin{definition}\label{def:T}
Let $T_r$ be the set of arithmetic columns $(\gamma,x)$ of width $r+1$ whose
truncation $\gamma$ is an arithmetic column of width $r$.
\end{definition}

\begin{theorem}[Reversibility]\label{thm:rev}
Let $r\ge1$ and let $\Gamma=(b_{i,j})$ be an arithmetic $Y$-frieze pattern of width
$r+1$.
\begin{enumerate}[label=\textup{(\alph*)},ref=\thetheorem(\alph*)]
\item\label{thm:rev:a} Some entry of the first row of $\Gamma$ equals $1$ or $2$.
\item\label{thm:rev:b} If $1+b_{1,m}$ is prime, then column $m+2$ or column $m+3$ of $\Gamma$
belongs to $T_r$.
\end{enumerate}
In particular, $\Gamma$ always has a column in $T_r$.
\end{theorem}

\begin{theorem}\label{thm:main}
Let $\mathcal{F}_r$ be the set of Coxeter frieze patterns of width $r$. For
$F\in\mathcal{F}_r$, let $\gamma(F)$ be column $1$ of $p_r(F)$. The map
\begin{equation}\label{eq:Phi}
  \Phi_r\colon\mathcal{F}_r\longrightarrow T_r,
  \qquad F\longmapsto(\gamma(F),a_0),
\end{equation}
is a well-defined bijection. Consequently
$|T_r|=C_{r+1}=\frac{1}{r+2}\binom{2r+2}{r+1}$.
\end{theorem}

\begin{corollary}\label{cor:fibres}
Let $\gamma$ be an arithmetic column generating $\Gamma$. The number of $x$ with
$(\gamma,x)\in T_r$ equals $|p_r^{-1}(\Gamma)|$. It is $1$ if $r$ is even, and $1$ or
$2$ if $r$ is odd.
\end{corollary}

\subsection{Structure of the argument}\label{sec:logic}
The two main steps are a reduction and its reversal.
\begin{enumerate}
\item \emph{Reduction} (Sections~\ref{sec:identities} and~\ref{sec:rev}).
Theorem~\ref{thm:rev} is proved solely in terms of the entries of $Y$-frieze patterns. No
Coxeter lift is assumed. The central statement is Proposition~\ref{prop:prime}.
\item \emph{Lifting} (Section~\ref{sec:lift}). Proposition~\ref{prop:lift} determines how a
lift of the truncated pattern must be adjusted before it is extended. Together with the
reduction it gives Theorem~\ref{thm:surj} by induction on the width, and then
Theorem~\ref{thm:main}. Surjectivity is used only in the preceding width, as the induction
hypothesis.
\end{enumerate}

\subsection{Results used from the literature}\label{sec:input}
From \cite{R} we use the following.
\begin{itemize}
\item Glide symmetry \cite[Theorem~1.5]{R}, which is due to \cite{dSG}.
\item The column identities \cite[Theorem~2.2, Remark~4 and Lemma~3.1]{R}.
\item The extension formula \cite[(4.2)]{R}.
\item For Corollary~\ref{cor:fibres} only, \cite[Lemmas~4.1 and~4.2]{R}.
\end{itemize}
None of these results depends on Theorem~\ref{thm:surj} or on \cite{SZ,TW}. The statements in
\cite{R} that assume surjectivity, namely \cite[Propositions~4.3 and~4.4]{R}, are not used.

We also use classical facts on Coxeter frieze patterns \cite{Cox,CC}: their
glide symmetry and periodicity, and the correspondence with triangulated polygons. The latter
is needed for the existence of the extension $F^+$ in Section~\ref{sec:lift} and for the
Catalan enumeration in Theorem~\ref{thm:main}.

\section{Identities for \texorpdfstring{$Y$}{Y}-frieze patterns}\label{sec:identities}

All patterns in this section have positive real entries. A pattern of width $n$ has the glide
symmetry \cite[Theorem~1.5]{R}, \cite{dSG}
\begin{equation}\label{eq:glide}
  b_{i,j}=b_{n+1-i,\,j+i+1}\qquad(0\le i\le n+1,\ j\in\Z),
\end{equation}
and hence period $n+3$ in $j$.

\emph{Notation for columns.} From now on $f$, $g$ and $h$ always denote the columns $-1$, $0$
and $1$ of the pattern of width $n$ under consideration, that is,
\begin{equation*}
  f_i=b_{i,-1},\qquad g_i=b_{i,0},\qquad h_i=b_{i,1}\qquad(0\le i\le n+1).
\end{equation*}
In particular $f_0=g_0=h_0=0$ and $f_{n+1}=g_{n+1}=h_{n+1}=0$. By translation, statements about
these columns apply to any consecutive columns. We put
\begin{equation}\label{eq:P}
  P_i=\prod_{k=1}^{i}\frac{g_k+1}{g_k}\quad(0\le i\le n),\qquad\text{so that}\qquad
  P_0=1,\quad (g_i+1)P_{i-1}=g_iP_i\quad(1\le i\le n).
\end{equation}

\begin{lemma}[Next column]\label{lem:next}
For every pattern of width $n$,
\begin{equation}\label{eq:R}
  h_i=(g_{i+1}+1)(P_i-1)\quad(0\le i\le n),\qquad P_n=1+h_n,
\end{equation}
\begin{equation}\label{eq:hplus}
  1+h_i=g_{i+1}(P_{i+1}-1)\quad(0\le i\le n-1).
\end{equation}
Moreover, every tuple of $n$ positive real numbers is a column of a unique
$Y$-frieze pattern of width $n$.
\end{lemma}

\begin{proof}
The formulas \eqref{eq:R} are \cite[Lemma~3.1]{R} and \cite[Theorem~2.2 and Remark~4]{R}. We
include a short proof, since it is also needed for the last statement. By \eqref{eq:Ydiamond}
with $j=0$,
\[
  g_ih_i=(1+g_{i+1})(1+h_{i-1})\qquad(1\le i\le n).
\]
We prove the first formula in \eqref{eq:R} by induction on $i$. For $i=0$ both sides are $0$.
Let $1\le i\le n$ and suppose that $h_{i-1}=(g_i+1)(P_{i-1}-1)$. By \eqref{eq:P},
\[
  1+h_{i-1}=1+(g_i+1)P_{i-1}-(g_i+1)=g_iP_i-g_i=g_i(P_i-1).
\]
Inserting this into the rule and dividing by $g_i$ gives $h_i=(1+g_{i+1})(P_i-1)$. This
completes the induction, and the last display, with $i+1$ in place of $i$, is
\eqref{eq:hplus}. For $i=n$ we have $g_{n+1}=0$, so $h_n=P_n-1$.

Now let $g_1,\dots,g_n$ be any positive real numbers. The rule above, starting from $h_0=0$,
determines $h_1,\dots,h_n$ uniquely, and they are positive. In the same way, the rule
\[
  f_ig_i=(1+f_{i+1})(1+g_{i-1})\qquad(1\le i\le n),
\]
which is \eqref{eq:Ydiamond} with $j=-1$, determines $f_n,\dots,f_1$ uniquely, starting from
$f_{n+1}=0$, and they are positive. So $g$ has a unique next column and a unique preceding
column. Repeating this in both directions gives the pattern and its uniqueness.
\end{proof}

\begin{lemma}[Preceding column]\label{lem:prev}
For every pattern of width $n$,
\begin{align*}
  f_i&=(g_{i-1}+1)\Bigl(\frac{P_n}{P_{i-1}}-1\Bigr)&&(1\le i\le n+1),\\
  1+g_i+f_{i+1}&=\frac{P_n\,g_i}{P_{i-1}}&&(1\le i\le n).
\end{align*}
In particular $f_1=P_n-1$.
\end{lemma}

\begin{proof}
By \eqref{eq:Ydiamond} with $j=-1$,
\[
  f_ig_i=(1+f_{i+1})(1+g_{i-1})\qquad(1\le i\le n).
\]
We prove the first formula by downward induction on $i$. For $i=n+1$ both sides are $0$, since
$f_{n+1}=0$ and $\frac{P_n}{P_n}-1=0$. Let $1\le i\le n$ and suppose that the first formula
holds for $i+1$, that is, $f_{i+1}=(g_i+1)\bigl(\frac{P_n}{P_i}-1\bigr)$. By \eqref{eq:P} we
have $\frac{g_i+1}{P_i}=\frac{g_i}{P_{i-1}}$. Therefore
\[
  1+f_{i+1}=1+\frac{P_n(g_i+1)}{P_i}-(g_i+1)=\frac{P_n\,g_i}{P_{i-1}}-g_i
  =g_i\Bigl(\frac{P_n}{P_{i-1}}-1\Bigr).
\]
Adding $g_i$ gives the second formula for $i$. Inserting $1+f_{i+1}$ into the rule above and
dividing by $g_i$ gives $f_i=(1+g_{i-1})\bigl(\frac{P_n}{P_{i-1}}-1\bigr)$, which is the first
formula for $i$. This completes the induction. For $i=1$ we have $g_0=0$ and $P_0=1$, so
$f_1=P_n-1$.
\end{proof}

\begin{lemma}[General entry]\label{lem:entry}
For every pattern $(b_{i,j})$ of width $n$ and $1\le a<c\le n$,
\begin{equation}\label{eq:E}
  b_{c-a-1,\,a+1}=\frac{g_ag_c}{P_{a-1}P_{c-1}}\,(P_c-P_{a-1})(P_{c-1}-P_a).
\end{equation}
\end{lemma}

\begin{proof}
Denote the right-hand side of \eqref{eq:E} by $E(a,c)$. All quantities in it are defined
for $1\le a<c\le n$. Since $P_i-P_{i-1}=P_{i-1}/g_i$, we get
\begin{equation}\label{eq:Eplus}
  1+E(a,c)=\frac{g_ag_c}{P_{a-1}P_{c-1}}\,(P_c-P_a)(P_{c-1}-P_{a-1}).
\end{equation}
Substituting this, one checks directly that
\begin{equation}\label{eq:Ediamond}
  E(a,c)E(a+1,c+1)=\bigl(1+E(a,c+1)\bigr)\bigl(1+E(a+1,c)\bigr)
  \qquad(a+2\le c\le n-1).
\end{equation}
Also $E(a,a+1)=0=b_{0,a+1}$ for $1\le a\le n-1$.

\emph{The case $a=1$.} We show $b_{c-2,2}=E(1,c)$ for
$2\le c\le n$ by induction on $c$. The inductive step from $c$ to $c+1$ is made only for
$c\le n-1$. The case $c=2$ is clear. Suppose the claim holds for some
$c$ with $2\le c\le n-1$. By \eqref{eq:Ydiamond},
$h_{c-1}b_{c-1,2}=(1+h_c)(1+E(1,c))$. By \eqref{eq:R} and \eqref{eq:hplus}, which applies
because $c\le n-1$,
\[
  \frac{1+h_c}{h_{c-1}}
  =\frac{g_{c+1}(P_{c+1}-1)}{(g_c+1)(P_{c-1}-1)}
  =\frac{g_{c+1}(P_{c+1}-1)\,P_{c-1}}{g_cP_c\,(P_{c-1}-1)}.
\]
Multiplying by \eqref{eq:Eplus} for $a=1$ gives $b_{c-1,2}=E(1,c+1)$. So only $g_1,\dots,g_n$ and
$P_0,\dots,P_n$ occur.

\emph{From $a$ to $a+1$.} Let $1\le a\le n-2$ and suppose that the formula holds for $a$ and
all $c$ with $a<c\le n$. We prove it for $a+1$ and all $c'$ with $a+1<c'\le n$, by induction on
$c'$. Write $c'=c+1$, so that $a+1\le c\le n-1$. If $c=a+1$, both sides are $0$. If
$a+2\le c\le n-1$, then by \eqref{eq:Ydiamond} the entry $b_{c-a-1,a+2}$ is determined by
$b_{c-a-1,a+1}$, $b_{c-a,a+1}$ and $b_{c-a-2,a+2}$. By \eqref{eq:Ediamond}, $E(a+1,c+1)$ is
determined in the same way by $E(a,c)$, $E(a,c+1)$ and $E(a+1,c)$. The second index
never exceeds $n$, so these quantities are all covered by the assumption for $a$ or by the
induction on $c'$.
\end{proof}

\begin{remark}[The boundary case]\label{rem:end}
The induction above stays within $c\le n$. For $c=n+1$ the corresponding entries are
\[
  b_{n-a,\,a+1}=\frac{g_a(P_n-P_a)}{P_{a-1}}\qquad(1\le a\le n-1).
\]
Indeed, $b_{n-a,a+1}=f_{a+1}$ by \eqref{eq:glide} and periodicity, and
$f_{a+1}=(g_a+1)(P_n-P_a)/P_a$ by Lemma~\ref{lem:prev}. This is also the limit of the
right-hand side of \eqref{eq:E} for $c=n+1$ if one puts $g_{n+1}=\varepsilon$ and
$P_{n+1}=P_n(1+\varepsilon)/\varepsilon$ and lets $\varepsilon\to0$. These entries are not
needed below.
\end{remark}

\begin{lemma}\label{lem:three}
For every pattern of width $n$ and $0\le a\le n-1$,
\[
  (1+g_a+g_{a+1})(1+g_{a+1}+g_{a+2})=(1+b_{1,a+1})\,g_{a+1}(1+g_{a+1}).
\]
\end{lemma}

\begin{proof}
Let $1\le a\le n-2$. We have $P_{a+1}-P_{a-1}=P_{a-1}(1+g_a+g_{a+1})/(g_ag_{a+1})$ and
the same with $a$ replaced by $a+1$. Substituting these into \eqref{eq:Eplus} with
$c=a+2$ and using $P_{a+1}/P_a=(1+g_{a+1})/g_{a+1}$ gives the claim. For $a=0$ the
claim is $1+g_1+g_2=g_1(1+b_{1,1})$, that is, $b_{1,0}b_{1,1}=1+b_{2,0}$, which is
\eqref{eq:Ydiamond}. For $a=n-1$ it is $1+g_{n-1}=g_nb_{1,n}$. By \eqref{eq:glide}
and periodicity $b_{1,n}=b_{n,n+2}=b_{n,-1}$, so this is again \eqref{eq:Ydiamond}.
\end{proof}

\begin{lemma}[Truncation]\label{lem:trunc}
Let $\Gamma=(b_{i,j})$ be a pattern of width $n\ge2$ with columns $g,h$ as above, and let
$\Gamma'=(b'_{i,j})$ be the pattern of width $n-1$ whose column $1$ is
$(h_1,\dots,h_{n-1})$. Then column $0$ of $\Gamma'$ is $(c_1,\dots,c_{n-1})$, where
\[
  c_i=g_i\Bigl(1-\frac{P_i}{P_n}\Bigr).
\]
The pattern $\Gamma'$ has period $n+2$ in $j$, and for $1\le i\le n-1$ its entries in one
period are
\[
  b'_{i,j}=\begin{cases}
  b_{i,j},&1\le j\le n-i,\\
  c_{n-i},&j=n+1-i,\\
  b_{n-i,\,j-(n+1-i)},&n+2-i\le j\le n+1,\\
  c_i,&j=n+2.
  \end{cases}
\]
In particular, if $\Gamma$ is arithmetic, then $\Gamma'$ is arithmetic if and only if
$c_1,\dots,c_{n-1}$ are integers.
\end{lemma}

\begin{proof}
\emph{Column $0$.} Define $c_i$ by the formula above for $1\le i\le n$. Then $c_n=0$, and
$c_i>0$ for $i\le n-1$ because $P_i<P_n$. By \eqref{eq:P},
\[
  1+c_i=(g_i+1)-\frac{g_iP_i}{P_n}=(g_i+1)\Bigl(1-\frac{P_{i-1}}{P_n}\Bigr)\qquad(1\le i\le n).
\]
Let $1\le i\le n-1$. The rule \eqref{eq:Ydiamond} in $\Gamma$ gives
$g_ih_i=(1+g_{i+1})(1+h_{i-1})$. Multiplying by $1-P_i/P_n$ we obtain
\[
  c_ih_i=(1+g_{i+1})\Bigl(1-\frac{P_i}{P_n}\Bigr)(1+h_{i-1})=(1+c_{i+1})(1+h_{i-1}).
\]
Since $h_0=0$ and $c_n=0$, this is the rule \eqref{eq:Ydiamond} in width $n-1$ for the
consecutive columns $(c_1,\dots,c_{n-1})$ and $(h_1,\dots,h_{n-1})$. By Lemma~\ref{lem:next},
the column preceding $(h_1,\dots,h_{n-1})$ in $\Gamma'$ is unique, so it is
$(c_1,\dots,c_{n-1})$.

\emph{The other entries.} By \eqref{eq:glide} in width $n-1$, the pattern $\Gamma'$ has period
$n+2$ and satisfies
\[
  b'_{i,j}=b'_{n-i,\,j-(n+1-i)}\qquad(1\le i\le n-1,\ j\in\Z).
\]

First let $1\le j\le n-i$. We show $b'_{i,j}=b_{i,j}$ by induction on $j$. For $j=1$ both sides
are $h_i$. Suppose the claim holds for some $j\ge1$, that is, columns $j$ of $\Gamma$ and
$\Gamma'$ agree in the rows $1,\dots,n-j$. By \eqref{eq:Ydiamond}, the entry in row $i$ of
column $j+1$ is determined by the entries in rows $i$ and $i+1$ of column $j$ and the entry in
row $i-1$ of column $j+1$. For $i\le n-j-1$ these rows of column $j$ are among $1,\dots,n-j$. So,
going from row $1$ to row $n-j-1$, columns $j+1$ of $\Gamma$ and $\Gamma'$ agree in these rows.

For $j=n+1-i$ the glide symmetry gives $b'_{i,j}=b'_{n-i,0}=c_{n-i}$. For
$n+2-i\le j\le n+1$ put $j_0=j-(n+1-i)$. Then $1\le j_0\le i=n-(n-i)$, so the first case applies
to the entry $(n-i,j_0)$, and $b'_{i,j}=b'_{n-i,j_0}=b_{n-i,j_0}$. Finally
$b'_{i,n+2}=b'_{i,0}=c_i$ by periodicity.

The last statement follows, since the four cases cover a full period $1\le j\le n+2$ and every
$c_i$ with $1\le i\le n-1$ occurs.
\end{proof}

\section{Reversibility}\label{sec:rev}

\begin{lemma}\label{lem:small}
Every arithmetic $Y$-frieze pattern has an entry equal to $1$ or $2$ in its first row.
\end{lemma}

\begin{proof}
Suppose that all entries of the first row are at least $3$. We show $g_i\ge1+g_{i-1}$ for $1\le i\le n+1$ by induction. For $i=1$ this is
$g_1\ge1$. If $g_{a+1}\ge1+g_a$ for some $0\le a\le n-1$, then
$1+g_a+g_{a+1}\le2g_{a+1}$, so Lemma~\ref{lem:three} gives
\[
  1+g_{a+1}+g_{a+2}\ge\frac{4\,g_{a+1}(1+g_{a+1})}{2g_{a+1}}=2(1+g_{a+1}),
\]
that is, $g_{a+2}\ge1+g_{a+1}$. For $i=n+1$ we obtain $0=g_{n+1}\ge1+g_n$, a
contradiction.
\end{proof}

\begin{proposition}\label{prop:prime}
Let $\Gamma=(b_{i,j})$ be an arithmetic $Y$-frieze pattern of width $n\ge2$, and
suppose that $p=1+b_{1,m}$ is prime. Then the truncation of column $m+2$ or the
truncation of column $m+3$ is an arithmetic column.
\end{proposition}

\begin{proof}
By translation let $m=-1$, so that $f_1=p-1$. Let $k$ be column $2$. As before, $P_i$
refer to $g$. By Lemma~\ref{lem:prev} and \eqref{eq:R},
\[
  p=1+f_1=P_n=1+h_n .
\]

\emph{Step 1: divisibility.} Put
\[
  L_i=1+g_i+f_{i+1}=\frac{p\,g_i}{P_{i-1}}\qquad(1\le i\le n),
\]
where the equality is Lemma~\ref{lem:prev}. The $L_i$ are positive integers. For
$i\ge2$, \eqref{eq:R} gives $h_{i-1}=(g_i+1)P_{i-1}-(g_i+1)$, so
$(g_i+1)P_{i-1}=p\,g_i(g_i+1)/L_i$ is an integer. Hence
\begin{equation}\label{eq:div}
  L_i\mid p\,g_i(g_i+1)\qquad(1\le i\le n).
\end{equation}
We note two special cases:
\begin{equation}\label{eq:Lends}
  L_1=p\,g_1,\qquad L_n=1+g_n .
\end{equation}
The first of these gives \eqref{eq:div} for $i=1$.

\emph{Step 2: the two truncations.} By Lemma~\ref{lem:trunc}, the truncation of $h$ is
arithmetic if and only if the numbers
\begin{equation}\label{eq:c}
  c_i=g_i-\frac{g_iP_i}{p}=g_i-\frac{g_i(g_i+1)}{L_i}\qquad(1\le i\le n-1)
\end{equation}
are integers. Here we used $g_iP_i=(g_i+1)P_{i-1}$. Now apply Lemma~\ref{lem:trunc} to
the columns $h,k$. By \eqref{eq:R} and \eqref{eq:hplus}, for $1\le i\le n-1$,
\[
  \prod_{l=1}^{i}\frac{1+h_l}{h_l}
  =\prod_{l=1}^{i}\frac{g_{l+1}(P_{l+1}-1)}{(g_{l+1}+1)(P_l-1)}
  =\frac{P_1}{P_{i+1}}\cdot\frac{P_{i+1}-1}{P_1-1}.
\]
For $i=n-1$, multiplying by $(1+h_n)/h_n=P_n/(P_n-1)$ shows that the full product is
$P_1/(P_1-1)$. So the truncation of $k$ is arithmetic if and only if the numbers
\begin{equation}\label{eq:cprime}
  c'_i=h_i\Bigl(1-\frac{P_{i+1}-1}{P_{i+1}}\Bigr)=\frac{h_i}{P_{i+1}}
  =\frac{g_{i+1}(P_i-1)}{P_i}=g_{i+1}-\frac{L_{i+1}}{p}\qquad(1\le i\le n-1)
\end{equation}
are integers. The exact criteria are therefore
\begin{equation}\label{eq:criteria}
\begin{aligned}
  \text{truncation of $h$ arithmetic}&\iff L_i\mid g_i(g_i+1)\ \text{ for }1\le i\le n-1,\\
  \text{truncation of $k$ arithmetic}&\iff p\mid L_i\ \text{ for }2\le i\le n .
\end{aligned}
\end{equation}
By \eqref{eq:Lends}, the first condition always holds for $i=n$, since $L_n=g_n+1$ divides
$g_n(g_n+1)$, and the second always holds for $i=1$, since $p$ divides $L_1=p\,g_1$. So in both cases we may equivalently let $i$ run over all of
$1,\dots,n$.

\emph{Step 3: one of the two conditions holds.} Suppose that both fail. Let $\nu$ be the
$p$-adic valuation, and put $Q_i=P_i/p$. Then
\begin{equation}\label{eq:Q}
  Q_{i-1}=\frac{g_i}{L_i},\qquad Q_i=\frac{g_i+1}{L_i}\qquad(1\le i\le n).
\end{equation}
By \eqref{eq:criteria} there is an $a$ with $L_a\nmid g_a(g_a+1)$. By \eqref{eq:div},
$\nu(L_a)=1+\nu(g_a(g_a+1))$. So $\nu(Q_{a-1})$ and $\nu(Q_a)$ are negative, and
\[
  \nu(Q_{a-1})+\nu(Q_a)=\nu\bigl(g_a(g_a+1)\bigr)-2\nu(L_a)=-1-\nu(L_a).
\]
Also by \eqref{eq:criteria} there is a $c$ with $p\nmid L_c$. Then $\nu(Q_{c-1})\ge0$ and $\nu(Q_c)\ge0$. By
\eqref{eq:Q} this forces $|a-c|\ge2$. By Lemma~\ref{lem:entry}, whose right-hand side
does not change when $a$ and $c$ are exchanged, the number
\[
  \frac{g_ag_c}{P_{a-1}P_{c-1}}(P_c-P_{a-1})(P_{c-1}-P_a)
  =L_aL_c\,(Q_c-Q_{a-1})(Q_{c-1}-Q_a)
\]
is a nonzero entry of $\Gamma$. If $\nu(x)\ne\nu(y)$,
then $\nu(x-y)=\min\{\nu(x),\nu(y)\}$. In each of the two differences one term has negative
valuation and the other has nonnegative valuation, so no cancellation occurs, and the
differences have valuations $\nu(Q_{a-1})$ and $\nu(Q_a)$. The valuation of this entry is
$\nu(L_a)+\nu(Q_{a-1})+\nu(Q_a)=-1$, so it is not an integer. This is a contradiction.
\end{proof}

\begin{proof}[Proof of Theorem~\ref{thm:rev}]
Part (a) is Lemma~\ref{lem:small} and part (b) is Proposition~\ref{prop:prime}. The
last statement follows because $2$ and $3$ are prime.
\end{proof}

\section{Lifting to Coxeter frieze patterns}\label{sec:lift}

Let $F$ be a Coxeter frieze pattern of width $r$ with quiddity sequence
$(a_1,\dots,a_{r+3})$. As in \cite[Section~4]{R}, let $F^+$ be the Coxeter frieze
pattern of width $r+1$ with quiddity sequence
\[
  (a_1,\dots,a_{r+1},\,a_{r+2}+1,\,1,\,a_{r+3}+1);
\]
it corresponds to gluing a triangle to a triangulated $(r+3)$-gon \cite{CC}. By
\cite[(4.2)]{R}, and since $a_{r+3}=a_0$,
\begin{equation}\label{eq:ext}
  \text{column $1$ of $p_{r+1}(F^+)$ is }(\gamma(F),a_0).
\end{equation}
Write the columns $0$ and $1$ of $F$ as
\[
  u_i=F(i,0)\quad(0\le i\le r+2),\qquad v_i=F(i-1,1)\quad(0\le i\le r+2).
\]
Then $u_0=u_{r+1}=1$, $u_{r+2}=0$, $v_0=0$, $v_1=v_{r+2}=1$ and $u_1=a_0$. The rule
\eqref{eq:Cdiamond} becomes
\begin{equation}\label{eq:uv}
  u_iv_{i+1}-u_{i+1}v_i=1\qquad(0\le i\le r+1).
\end{equation}
In particular
\begin{equation}\label{eq:gcd}
  \gcd(u_i,u_{i+1})=\gcd(v_i,v_{i+1})=1\qquad(0\le i\le r+1).
\end{equation}

\begin{lemma}\label{lem:two}
For $0\le a<b\le r+2$ we have $F(b-a-1,a+1)=u_av_b-u_bv_a$. This also holds for arrays
with positive real entries satisfying \eqref{eq:Cdiamond}.
\end{lemma}

\begin{proof}
Let $G(a,b)=u_av_b-u_bv_a$. For $a=0$ we get $G(0,b)=v_b=F(b-1,1)$. By \eqref{eq:uv},
$G(a,a+1)=1$ for all $a$. Expanding the products gives
\[
  G(a,b)G(a+1,b+1)-G(a,b+1)G(a+1,b)=G(a,a+1)G(b,b+1)=1,
\]
which is the rule \eqref{eq:Cdiamond} that determines column $a+2$ of $F$ from column
$a+1$, starting from row $0$. The claim follows by induction on $a$.
\end{proof}

\begin{lemma}\label{lem:lambda}
Let $x>0$, let $\Gamma$ be the $Y$-frieze pattern of width $r+1$ whose column $1$ is
$(\gamma(F),x)$, and let $f,g$ be its columns $-1,0$. Put $\lambda=a_0/x$. Then
\begin{align*}
  g_j&=u_{j+1}v_j+\lambda\,v_jv_{j+1}&&(1\le j\le r+1),\\
  f_{j+1}&=u_{j+1}v_j+\lambda^{-1}u_ju_{j+1}&&(0\le j\le r).
\end{align*}
\end{lemma}

\begin{proof}
Put $n=r+1$ and let $P_i$ refer to $g$, so $P_n=1+x$ by \eqref{eq:R}. The truncation of
column $1$ of $\Gamma$ is column $1$ of $p_r(F)$. Let $c$ be column $0$ of $p_r(F)$, and put
$c_n=0$. By \eqref{eq:p},
\begin{equation}\label{eq:cuv}
  c_j=u_{j+1}v_j,\qquad 1+c_j=u_jv_{j+1}\qquad(1\le j\le n),
\end{equation}
where the case $j=n$ follows from $u_{r+2}=0$ and $u_{r+1}=v_{r+2}=1$. By
Lemma~\ref{lem:trunc} and \eqref{eq:P},
\begin{equation}\label{eq:cP}
  c_j=g_j\Bigl(1-\frac{P_j}{P_n}\Bigr),\qquad
  1+c_j=(g_j+1)\Bigl(1-\frac{P_{j-1}}{P_n}\Bigr)\qquad(1\le j\le n).
\end{equation}

Now, let $e_j=g_j-c_j=g_jP_j/P_n=(g_j+1)P_{j-1}/P_n$. For
$2\le j\le n$, \eqref{eq:cP} and \eqref{eq:cuv} give
\[
  \frac{e_j}{e_{j-1}}=\frac{g_j+1}{g_{j-1}}=\frac{1+c_j}{c_{j-1}}
  =\frac{u_jv_{j+1}}{u_jv_{j-1}}=\frac{v_jv_{j+1}}{v_{j-1}v_j}.
\]
So $e_j/(v_jv_{j+1})$ does not depend on $j$. For $j=1$ we have $e_1=(g_1+1)/P_n$ and
$u_1v_2=1+c_1=(g_1+1)x/P_n$. Hence $e_1=u_1v_2/x=\lambda v_1v_2$, and
$e_j=\lambda v_jv_{j+1}$ for all $j$.

For $j=0$ the claim is $f_1=x=\lambda^{-1}u_1$, which holds since
$f_1=P_n-1$ by Lemma~\ref{lem:prev}. Let $1\le j\le r$. By Lemma~\ref{lem:prev} and
\eqref{eq:cP},
\[
  f_{j+1}=\frac{g_j(P_n-P_j)}{P_{j-1}}=\frac{c_jP_n}{P_{j-1}},\qquad
  e_j\,(f_{j+1}-c_j)=\frac{(g_j+1)P_{j-1}}{P_n}\cdot\frac{c_j(P_n-P_{j-1})}{P_{j-1}}
  =c_j(1+c_j).
\]
By \eqref{eq:cuv} the right-hand side is $u_{j+1}v_j\cdot u_jv_{j+1}$. Dividing by
$e_j=\lambda v_jv_{j+1}$ gives $f_{j+1}-c_j=\lambda^{-1}u_ju_{j+1}$.

Additionally,
\[
  g_j=c_j+e_j=u_{j+1}v_j+\lambda v_jv_{j+1}\qquad(1\le j\le n=r+1).
\]
\end{proof}

\begin{remark}\label{rem:diagonal}
Lemma~\ref{lem:lambda} is a form of \cite[Lemma~2.1]{R}, which expresses the two diagonals
$\beta,\tilde\beta$ of $\Gamma$ in terms of the diagonal $\alpha$ of the truncated pattern.
By glide symmetry $\alpha_i=c_{r+1-i}$, $\beta_i=f_{r+2-i}$ and
$\tilde\beta_i=g_{r+2-i}$. That lemma is stated for $r\ge2$, whereas the direct proof above
covers all $r\ge1$.
\end{remark}

\begin{proposition}\label{prop:lift}
Let $(\gamma,x)$ be an arithmetic column of width $r+1$ with $\gamma=\gamma(F)$ for
some Coxeter frieze pattern $F$ of width $r$. Then there is a Coxeter frieze pattern
$F_1$ of width $r$ with $p_r(F_1)=p_r(F)$ and $a_0(F_1)=x$. If $r$ is even, then
$F_1=F$.
\end{proposition}

\begin{proof}
Write $\lambda=a_0/x=s/t$ with coprime positive integers $s,t$. The entries $f_{j+1}$
and $g_j$ in Lemma~\ref{lem:lambda} are integers, so
\[
  t\mid v_jv_{j+1}\quad(1\le j\le r+1),\qquad
  s\mid u_ju_{j+1}\quad(0\le j\le r).
\]
Since $v_1=1$, we get $t\mid v_2$. By \eqref{eq:gcd}, $t$ is then coprime to $v_3$, so
$t\mid v_4$, and so on. Thus $t\mid v_j$ for all even $j\le r+2$. In the same way,
starting from $u_0=1$, we get $s\mid u_j$ for all odd $j\le r+1$.

\emph{Case $r$ even.} Then $t\mid v_{r+2}=1$ and $s\mid u_{r+1}=1$. So $\lambda=1$ and
$a_0=x$, and we take $F_1=F$.

\emph{Case $r$ odd.} Define
\[
  F_1(i,m)=\begin{cases}F(i,m),&i\text{ even},\\
  \lambda^{(-1)^{m+1}}F(i,m),&i\text{ odd}.\end{cases}
\]
In \eqref{eq:Cdiamond} the two factors in row $i$ lie in columns $m$ and $m+1$, and so
do the factors in rows $i\pm1$. So the powers of $\lambda$ cancel, and $F_1$ satisfies
\eqref{eq:Cdiamond}. Its rows $0$ and $r+1$ consist of $1$'s because $r+1$ is even. For
the same reason $F_1(i+1,m)F_1(i-1,m+1)=F(i+1,m)F(i-1,m+1)$. The columns $0$ and $1$
of $F_1$ are given by
\[
  u'_i=\begin{cases}u_i,&i\text{ even},\\ \frac ts\,u_i,&i\text{ odd},\end{cases}
  \qquad
  v'_i=\begin{cases}\frac st\,v_i,&i\text{ even},\\ v_i,&i\text{ odd},\end{cases}
\]
and these are integers by the divisibilities above. By Lemma~\ref{lem:two} the entries
$F_1(b-a-1,a+1)$ with $0\le a<b\le r+2$ are integers. The glide symmetry
$F(i,m)=F(r+1-i,m+i+1)$ of $F$ carries over to $F_1$, since for odd $i$ the numbers $m$ and
$m+i+1$ have the same parity. Up to this symmetry, the entries above are all entries of
$F_1$. So $F_1$ is a Coxeter frieze pattern with $p_r(F_1)=p_r(F)$, and
$a_0(F_1)=u'_1=\lambda^{-1}a_0=x$.
\end{proof}

\begin{proof}[Proof of Theorem~\ref{thm:surj}]
We use induction on $r$. For $r=1$ the rule \eqref{eq:Ydiamond} reads
$b_{1,j}b_{1,j+1}=1$, so all entries equal $1$, and this pattern is the image of the
Coxeter frieze pattern with quiddity sequence $(1,2,1,2)$. Suppose that $p_r$ is
surjective, and let $\Gamma$ be an arithmetic $Y$-frieze pattern of width $r+1$. By
Theorem~\ref{thm:rev} we may translate $\Gamma$ so that its column $1$ is
$(\gamma,x)\in T_r$. By the induction hypothesis $\gamma=\gamma(F)$ for some $F$. Take
$F_1$ as in Proposition~\ref{prop:lift}. By \eqref{eq:ext}, column $1$ of
$p_{r+1}(F_1^+)$ is $(\gamma,x)$, so $\Gamma=p_{r+1}(F_1^+)$.
\end{proof}

\begin{proof}[Proof of Theorem~\ref{thm:main}]
By \eqref{eq:ext}, $\Phi_r(F)$ is column $1$ of $p_{r+1}(F^+)$, and its truncation is
column $1$ of $p_r(F)$. So $\Phi_r(F)\in T_r$. If $\Phi_r(F)=\Phi_r(F')$, then
$p_r(F)=p_r(F')$, and the quiddity sequences of $F$ and $F'$ agree at $a_0$. By
\eqref{eq:quid} they agree everywhere (compare \cite[(4.4)]{R}), so $F=F'$. Finally,
let $(\gamma,x)\in T_r$. By Theorem~\ref{thm:surj} we have $\gamma=\gamma(F)$ for some
$F$, and Proposition~\ref{prop:lift} gives $F_1$ with $\Phi_r(F_1)=(\gamma,x)$. The
enumeration follows from the bijection of Conway and Coxeter \cite{CC} between Coxeter
frieze patterns of width $r$ and triangulations of an $(r+3)$-gon.
\end{proof}

\begin{proof}[Proof of Corollary~\ref{cor:fibres}]
We have $\gamma(F)=\gamma$ if and only if $p_r(F)=\Gamma$. So $\Phi_r$ restricts to a
bijection from $p_r^{-1}(\Gamma)$ to the set of $(\gamma,x)\in T_r$. This set is nonempty by
Theorem~\ref{thm:surj}. If $r$ is even, then $p_r$ is injective by \cite[Lemma~4.1]{R}. In
general, Lemma~\ref{lem:small} provides an $m$ for which $1+b_{1,m}\in\{2,3\}$ is prime. Then
$p_r^{-1}(\Gamma)$ has at most two elements by \cite[Lemma~4.2]{R}.
\end{proof}

\section{Examples and remarks}\label{sec:remarks}

\begin{example}\label{ex:one}
Let $r=1$. The Coxeter frieze patterns have quiddity sequences
$(a_0,a_1,a_2,a_3)=(1,2,1,2)$ and $(2,1,2,1)$, and both map to the unique
arithmetic $Y$-frieze pattern of width $1$, whose entries are all $1$. The
arithmetic columns of width $2$ are $(1,1)$, $(1,2)$, $(2,1)$, $(2,3)$ and
$(3,2)$, so $T_1=\{(1,1),(1,2)\}$. The last entry, $a_0$, separates the two
Coxeter frieze patterns.
\end{example}

\begin{example}\label{ex:two}
Let $r=2$. Then $|T_2|=C_3=5$, and $\Phi_2$ is given by
\[
\begin{array}{c|c}
(a_0,a_1,a_2,a_3,a_4) & (\gamma,x)\\ \hline
(1,2,2,1,3) & (3,2,1)\\
(1,3,1,2,2) & (2,1,1)\\
(2,1,3,1,2) & (2,3,2)\\
(2,2,1,3,1) & (1,1,2)\\
(3,1,2,2,1) & (1,2,3)
\end{array}
\]
\end{example}

\begin{remark}[Overlap with \cite{TW} and \cite{R}]\label{rem:overlap}
The estimate in Lemma~\ref{lem:small} plays the same role as \cite[Lemma~4.10(1)]{TW}, and
Lemma~\ref{lem:three} is equivalent to \cite[Corollary~4.6]{TW}. We include direct proofs
because these explicit forms are needed above. The primality condition in
Theorem~\ref{thm:rev:b} is the one in \cite[Lemma~4.2]{R}: if $\Gamma=p_{r+1}(F')$ and
$1+b_{1,m}$ is prime, then one of the two quiddity entries of $F'$ whose product is
$1+b_{1,m}$ equals $1$.
\end{remark}

\begin{remark}[Comparison with \cite{SZ} and \cite{TW}]\label{rem:compare}
The proof in \cite{SZ} does not reduce the width. It constructs a rational lift of the given
pattern directly and, for odd width, rescales it to an integral one \cite[Lemma~10]{SZ}. The
rescaling in Proposition~\ref{prop:lift} for odd $r$ is similar in spirit, but it starts from
an integral lift of the truncated pattern, and the factor $\lambda$ is prescribed by the
additional entry $x$. The proof in \cite{TW} is an induction in which certain
configurations in the first row are removed, so that the width drops by $2$, $3$ or $4$. The
corresponding lifting steps are \cite[Propositions~4.14, 4.19 and~4.22]{TW}, which play the
role of Proposition~\ref{prop:lift}. The width-one reduction in
Proposition~\ref{prop:prime}, where the failure of both truncations produces a nonintegral
entry of the original pattern, is not used in either paper.
\end{remark}

\end{document}